\pdfoutput=1

\documentclass[11pt, a4paper]{article}
\usepackage{hyperref}
\usepackage[left=3cm, right=3cm, bottom=2.5cm]{geometry}

\usepackage[utf8]{inputenc}
\usepackage[T1]{fontenc}
\usepackage{lmodern}
\usepackage{microtype}
\usepackage{float}
\usepackage{graphicx}
\usepackage{comment}
\usepackage{amsmath,amssymb,amsthm}
\usepackage{mathtools}
\usepackage{cleveref}
\usepackage{array}
\usepackage[dvipsnames]{xcolor}
\usepackage{paralist}

\definecolor{cb-yellow}{RGB}{221,170,51}
\definecolor{cb-red} {RGB}{187,85,102}
\definecolor{cb-teal}{RGB}{0,153,136}
\definecolor{cb-blue} {RGB}{0,68,136}
\definecolor{cb-green}{RGB}{17,119,51}
\definecolor{cb-purple} {RGB}{170,68,153}
\definecolor{cb-palegrey} {RGB}{221,221,221}

\usepackage{tikz,pgfplots}
\usetikzlibrary{positioning}
\pgfplotsset{compat=1.18}

\hypersetup{
  pdfauthor={Joseph Leach, Maximilian Wiesmann},
  pdftitle={Single-path-tracking for Bregman estimation in
linear entropic covariance models},
  pdfsubject={},
  pdfkeywords={},
    colorlinks=true,
    linkcolor=cb-red,
    filecolor=magenta,      
    urlcolor=cb-purple,
    citecolor=cb-yellow
}

\newtheorem{theorem}{Theorem}
\numberwithin{theorem}{section}
\newtheorem{corollary}[theorem]{Corollary}
\newtheorem{proposition}[theorem]{Proposition}
\newtheorem{lemma}[theorem]{Lemma}

\newtheorem{definition}[theorem]{Definition}

\theoremstyle{remark}
\newtheorem{remark}[theorem]{Remark}
\newtheorem{examplex}[theorem]{Example}
\newenvironment{example}
{\pushQED{\qed}\examplex}
{\popQED\endexamplex}

\newcommand{\LL}{\mathbb{L}}
\newcommand{\PP}{\mathbb{P}}
\newcommand{\RR}{\mathbb{R}}

\newcommand{\CC}{\mathbb{C}}
\newcommand{\ZZ}{\mathbb{Z}}

\renewcommand{\SS}{\mathbb{S}}
\newcommand{\Cconv}{\underline{\Conv}(\SS^n_+)}

\newcommand{\cM}{\mathcal{M}}
\newcommand{\cL}{\mathcal{L}}
\newcommand{\cB}{\mathcal{B}}
\newcommand{\cE}{\mathcal{E}}

\newcommand{\cN}{\mathcal{N}}

\newcommand{\fL}{\mathfrak{L}}

\renewcommand{\d}{\mathrm{d}}

\DeclareMathOperator{\de}{de}
\DeclareMathOperator{\ch}{ch}
\DeclareMathOperator{\lca}{lca}
\DeclareMathOperator{\tr}{tr}
\DeclareMathOperator{\argmin}{argmin}

\DeclareMathOperator{\Id}{Id}
\DeclareMathOperator{\Gr}{Gr}
\DeclareMathOperator{\diag}{diag}
\DeclareMathOperator{\Conv}{Conv}
\DeclareMathOperator{\dom}{dom}

\newcommand\restr[2]{{
  \left.\kern-\nulldelimiterspace 
  #1 
  \littletaller 
  \right|_{#2} 
  }}
\newcommand{\littletaller}{\mathchoice{\vphantom{\big|}}{}{}{}}

\usepackage{listings}

\usepackage{algorithm}
\usepackage{algpseudocode}

\usepackage[backend=biber,style=numeric,maxnames=99]{biblatex}
\DefineBibliographyStrings{english}{
  in = {}
}
\AtBeginBibliography{\small}

\title{\bf Single-path-tracking for Bregman estimation in linear entropic covariance models}
\date{\today}
\author{Joseph Leach \and Maximilian Wiesmann}

\begin{document}

\maketitle

\begin{abstract}
We develop a single path homotopy continuation method for Bregman estimation in linear entropic covariance models. This includes maximum likelihood estimation in linear concentration models, dual maximum likelihood estimation in linear covariance models and minimisation of the generalised quantum relative entropy.  Utilising the convex geometry of the problem, we show that the unique estimator can be reached from a known starting solution along a single nonsingular path, even if the score equations have numerous solutions. Moreover, homotopies between different models can be naturally included in the framework, which we use to develop a Metropolis--Hastings tree inference algorithm for Brownian motion tree models. In numerical experiments, we compare our procedure to iterative Bregman projections, achieving substantial speed-ups for some model families.
\end{abstract}

\section{Introduction}

A \emph{linear entropic covariance model} is a statistical model defined as the set of all covariance matrices $\Sigma$ such that the gradient $\nabla F$ applied to $\Sigma$ lies in a fixed linear space $\cL$, where $F$ is an entropy-like function satisfying suitable convexity and smoothness properties, i.e.\
\[
    \cM_{F}(\cL)=\{\Sigma \in \SS_+^n\colon \nabla F(\Sigma) \in \cL\}.
\]
Here, $\SS_+^n$ denotes the space of $n\times n$ positive definite matrices. These models have been introduced by Zwiernik \cite{zwiernik2025entropic}, providing a unified framework for \emph{linear concentration models} (where $F(\Sigma) = -\log \det \Sigma$ is the Gaussian entropy) \cite{dempster1972covariance}, \emph{Gibbs manifolds} (where $F(\Sigma) = -\tr(\Sigma - \Sigma\log\Sigma)$ is the von Neumann entropy) \cite{pavlov2024gibbs} and others. \par

A crucial procedure in statistics is parameter estimation. Given a sample covariance matrix $S$, a natural estimation technique for linear entropic covariance models is minimisation of the \emph{Bregman divergence} \cite{bregman1967relaxation, zwiernik2025entropic}
\[
    D_F(S,\Sigma) \coloneqq  F(S) - F(\Sigma) - \langle \nabla F(\Sigma), S-\Sigma\rangle \quad \text{subject to } \Sigma\in\cM_F(\cL).
\]
For the two specialisations considered above, the Bregman divergence becomes the Kullback--Leibler divergence in the case of linear concentration models and the quantum relative entropy in the case of Gibbs manifolds. The minimiser $\hat{\Sigma} = \argmin_{\Sigma \in \cM_F(\cL)} D_F(S,\Sigma)$ is called the \emph{Bregman estimator}. Under mild assumptions on $F$ and $\cL$, existence, uniqueness and consistency of $\hat{\Sigma}$ can be guaranteed \cite{zwiernik2025entropic}. Proposed algorithms for computing the Bregman estimator roughly fall into the following two dichotomous categories. 

The loss function for Bregman estimation is strictly convex in $L = \nabla F(\Sigma)$ and hence amenable to standard machinery from convex optimisation. One such approach is the \emph{Iterative Bregman Projection (IBP)} algorithm \cite{bauschke1997legendre,zwiernik2025entropic}. It uses a similar idea as the well-known Iterative Proportional Scaling (IPS) algorithm for exponential families which dates back to the 1930s and has been reinvented many times, see \cite{bishop1975discrete}. Convergence is usually fast, but the runtime might depend heavily on the input representation, see e.g.\ \cite{coons2024classical}. 

Alternatively, one can solve for all (complex) critical points of the loss function and then select the optimal value. Solving the critical equations can be done numerically using \emph{homotopy continuation} which has been studied for linear covariance models in \cite{sturmfels2020estimating}. This approach also works in non-convex settings. It is, however, computationally expensive since it requires path-tracking for at least as many paths as there are complex critical points. This number (known as the ML degree in the case of maximum likelihood estimation \cite{catanese2006maximum}) can grow quickly with the model size. A benefit is that model changes, i.e.\ varying the linear space $\cL$, fit naturally into the same framework. 

In this paper we resolve this dichotomy by introducing a \emph{single-path-tracking method} for Bregman estimation. The idea is to choose a data point $S_0$ where the Bregman estimator is trivial to compute (such as $S_0\in \cM_F(\cL)$), and then track this \emph{one particular solution} along a homotopy from $S_0$ to the data point $S$ of interest. For a general parametric system of equations it is generally not true that tracking the global optimiser leads again to a global optimiser. However, in the case of linear entropic covariance models, correctness of the method follows from the beautiful geometry of Bregman estimation: if the Bregman estimator $\hat{\Sigma}$ exists, it is the \emph{unique positive definite solution} to the system of equations
\begin{equation}
    \label{eq:intro_Bregman_equs}
    \nabla F(\Sigma) \in \cL \quad \text{and} \quad \Sigma - S \in \cL^\perp,
\end{equation}
see Theorem \ref{thm:Entropic_Uniqueness} \cite{zwiernik2025entropic}. Therefore, the only crucial condition that needs to be checked is that no two solution paths may cross. This follows from nonsingularity of the system's Jacobian, which is our main theoretical result (Theorem \ref{thm:EntropicJacobian}). 

We find that our single-path-tracking method performs at speeds comparable to IBP, while allowing for substantial speed-ups for some model families (see Section \ref{subsec:num_comp}). Another advantage is that the framework naturally allows for changes in the linear space by constructing a homotopy between 
two linear spaces $\cL_1$ and $\cL_2$ inside a Grassmannian; see \cite{breiding2026numerical} for a recent discussion of linear subspace homotopies. Depending on the data, the resulting path can be shorter than recomputing the Bregman estimate for $\cL_2$ via a data homotopy.
We use this idea to set up a Metropolis--Hastings algorithm for \emph{tree inference} of Brownian motion tree models, a particular class of linear covariance models.\par

The idea of a single-path-tracking algorithm for maximum likelihood estimation has already appeared in \cite[Section 8]{toricMLDegree} in the context of discrete log-affine models, where the likelihood equations take a form very similar to \eqref{eq:intro_Bregman_equs}. In there, the authors suggest to change the coordinate scaling of the model such that the maximum likelihood estimator is rational (equivalently, the ML degree is 1) and then track the estimator as the scaling is changed to the desired value. Our approach relies on changing the data, not the model scaling, thus allowing one to perform the method even in scenarios where there is no model scaling achieving ML degree 1. We discuss the log-affine setting in Section \ref{sec:log-affine}.\par

The single-path-tracking method works in the more general framework of \emph{exponential varieties} \cite{ExponentialVarieties}. The main result in \cite{ExponentialVarieties}, Theorem 4.5, establishes a bijection between a positive exponential variety and the interior of the convex set of sufficient statistics. This is a generalisation of the fact that there is a unique solution to \eqref{eq:intro_Bregman_equs} in the cone of positive definite matrices. Our method naturally extends to the framework of exponential varieties. However, we choose to focus our presentation on linear entropic covariance models, since there is not necessarily a statistical interpretation of any given hyperbolic exponential variety (see also the discussion around \cite[Conjecture 3.5]{ExponentialVarieties}).

\paragraph{Outline of the article.}
In Section \ref{sec:log-affine} we begin with a discussion of the simpler but conceptually similar case of discrete log-affine models, expanding on the work done in \cite[Section 8]{toricMLDegree}, before treating Bregman estimation of linear entropic covariance models in Section \ref{sec:entropic_covariance}. In Section \ref{sec:model_selection} we explain how our method can accommodate for model changes and present a Metropolis--Hastings algorithm for model selection. We illustrate our methods concretely for Brownian motion tree (BMT) models in Section \ref{sec:BMT}.
The algorithms discussed in Section \ref{sec:log-affine} and \ref{sec:BMT} are implemented in \texttt{HomotopyContinuation.jl} \cite{breiding2018homotopycontinuation} and we present runtime comparisons with iterated Bregman projections. In the final subsection \ref{subsec:dual_to_primal} we explain how the dual MLE (the Bregman estimator) of a linear covariance model can be used as an initialisation for gradient ascent to find the (primal) MLE.
All implementations can be found on our Zenodo page \cite{zenodo}.

\paragraph{Acknowledgments.} The authors thank Aida Maraj and Oskar Henriksson for helpful discussions. In particular, the adaptation of the algorithm for MLE of log-affine models in \cite[\S 8]{toricMLDegree} that we present in Algorithm \ref{alg:log_affine} was suggested to us by Oskar.
Parts of this work were done while JL was visiting MPI-CBG, as a research intern and as a participant of ``Dive Into Research: Combinatorics in Algebraic Statistics and Game Theory'', funded by DFG grant SPP 2458 (Combinatorial Synergies). JL thanks MPI-CBG for its hospitality.

\paragraph{Disclosure of AI use.} The authors used ChatGPT 6.2 Astra to create a referee report which caught many minor errors. All ideas and mathematical arguments were developed by the authors. The text and the software code were written solely by the authors, and the authors take full responsibility for the contents of the paper.

\section{Log-affine models}
\label{sec:log-affine}
As a warm-up, we begin by discussing a single-path-tracking homotopy method for maximum likelihood estimation in toric (discrete log-affine) models. Many ideas encountered here will carry over to the case of linear entropic covariance models.

\begin{definition}
    Let $A\in\ZZ^{d\times n}$ be an integer matrix with $\mathbf{1}=(1,\dots,1)$ in its rowspan, and let $c\in\RR^n_{+}$. The \emph{log-affine model} $\cM_{A,c}$ is the set of probability distributions
    \[
        \cM_{A,c} = \left\{ p\in \Delta_{n-1} \,:\, \log p \in \log c + \mathrm{rowspan}(A) \right\}.
    \]
    Here, $\Delta_{n-1}$ is the probability simplex $\Delta_{n-1} = \{(p_1,\dots,p_n) \in \RR_+^n \,:\, p_1 + \dots + p_n = 1\}$.
\end{definition}
Any log-affine model is a discrete full regular exponential family, and the converse holds if one would allow for real valued matrices $A\in\RR^{d\times n}$, see e.g.\ \cite{sullivant2023algebraic}. Crucially for us, a log-affine model can be represented as the intersection of a toric variety with the probability simplex $\Delta_{n-1}$. This geometric viewpoint will be helpful in understanding our algorithm, and we explain it in the following subsection.

\subsection{Toric varieties and Birch's Theorem}

For everything that follows we assume the matrix $A$ to have $\mathbf{1}$ in its rowspan.

\begin{definition}
    Let $c\in\RR^n_{+}$ be a positive scaling. The \emph{scaled projective toric variety} $V_{A,c}$ is the Zariski closure of the image of the monomial map
\[
    \varphi_{A,c}\colon (\CC^*)^d\rightarrow \PP^{n-1},\quad \theta \mapsto (c_1 \theta^{a_1} : \dots : c_n\theta^{a_n}),
\]
where the $a_i$'s are the columns of the design matrix $ A\in \ZZ ^{d \times n}$.
\end{definition}

The following identification between log-affine models and toric varieties is standard in algebraic statistics, see e.g.\ \cite[\S 6]{sullivant2023algebraic}.

\begin{proposition}
Any log-affine model $\cM_{A,c}$ is an intersection of a toric variety with the probability simplex, $\cM_{A,c} = V_{A,c}\cap \Delta_{n-1}.$
\end{proposition}

\begin{figure}
    \centering
    \includegraphics[width=0.4\linewidth]{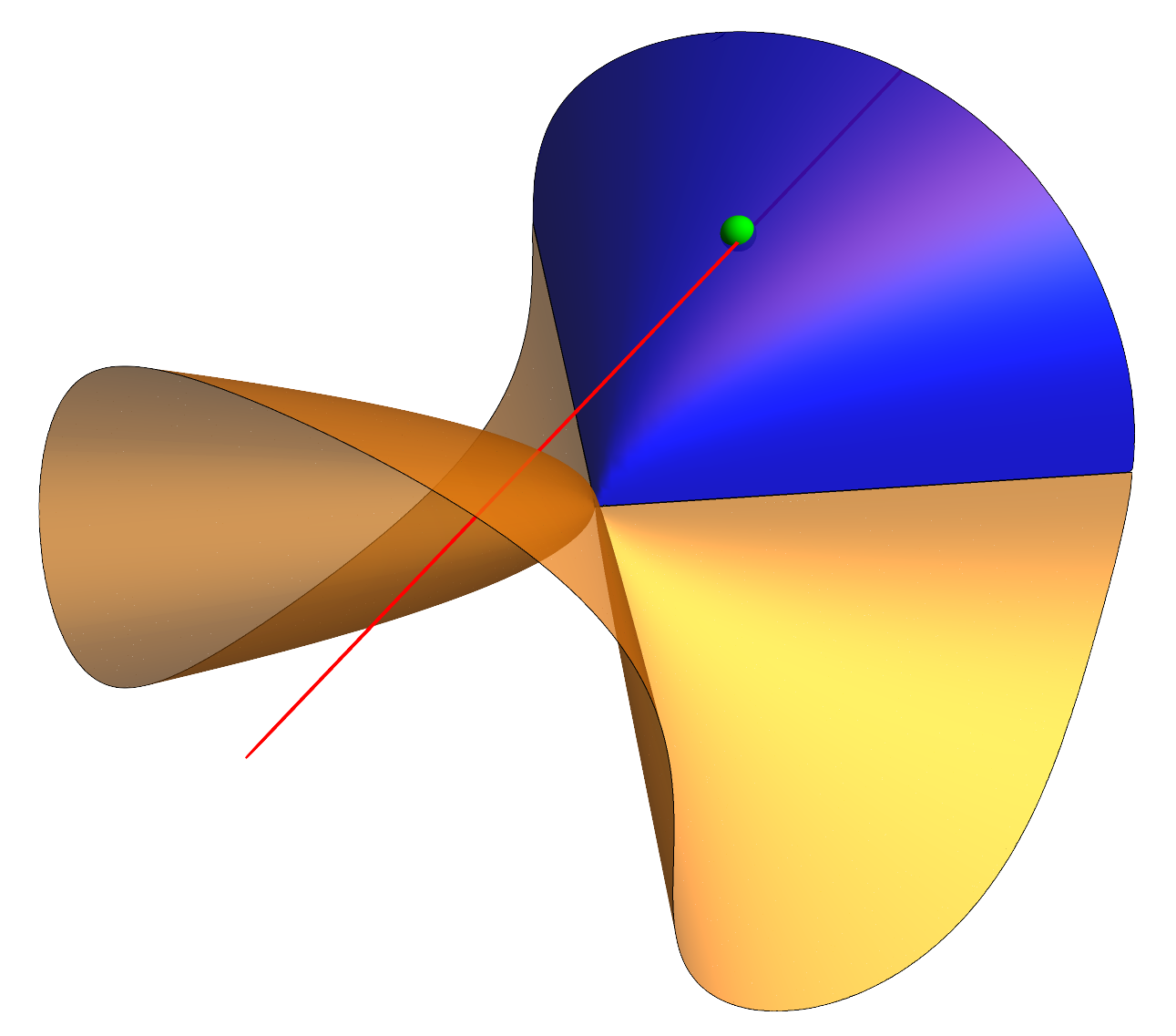}
    \caption{An illustration of Birch's Theorem: the MLE (green dot) is the unique intersection point of an affine linear space $L_{A,u}$ (red) with the model $\cM_{A,c}$ (blue) inside the toric variety $V_{A,c}$ (yellow).}
    \label{fig:Birch}
\end{figure}

We shall be principally concerned in this section with finding the maximum likelihood estimate (MLE) $p^{\star}$ for a log-affine model $\cM_{A,c}$ and positive data $u \in \RR^n_+$. Without loss of generality, we assume the data to be normalised, i.e.\ $u \in \Delta_{n-1}$. The MLE is the minimiser of the Kullback--Leibler divergence between $u$ and $\cM_{A,c}$, i.e.
\begin{equation*}
    \label{eq:MLE_toric_def}
    p^{\star} = \argmin_{p\in \cM_{A,c}} D_{KL}(u, p).
\end{equation*}
The following theorem, known as Birch's Theorem, is crucial to our method; for a proof see \cite[Proposition 2.1.5]{drton2009lectures}. An illustration is given in Figure \ref{fig:Birch}.

\begin{theorem}
    \label{thm:Birch}
    Let $c \in \RR_+^n$ be a positive scaling, $u\in\Delta_{n-1}$ a data point and $A\in \ZZ^{d \times n}$ a design matrix. The MLE $p^{\star}\in\cM_{A,c}$ for data $u$ is the unique positive point in the intersection of $V_{A,c}$ with the affine linear space $L_{A,u}:= u +\ker(A)$.
\end{theorem}

By normalising the design matrix $A$ using the Smith normal form, we may assume that the parametrisation $\varphi_{A,c}$ has fibres $\CC^*$, so, up to rescaling the parameters, we can equivalently compute the MLE in the $\theta$ coordinates. We write $\theta^{\star}$ for an element of $ \varphi_{A,c}^{-1}(p^{\star})$.

The key idea, similar to what is outlined in \cite[Section 8]{toricMLDegree}, is that if we start with data $u_0$ for which it is easy to find the MLE (e.g.\ $u_0\in\cM_{A,c}$), then we can numerically track $\theta^{\star}(u_0)$ through a continuous change in the data to our original data $u$. Theorem~\ref{thm:Birch} guarantees that the MLE of the model with easy data $u_{0}$ will track to the MLE with the original data $u$, as the uniqueness ensures both that we cannot leave the positive orthant and that the (positive) solution to the score equations that we end up with is the MLE.

\subsection{Single-path-tracking algorithm for MLE of log-affine models}

We start with a simple lemma, giving a choice for $u_0$ which makes the computation of the initial MLE $p^{\star}_0$ trivial. For any vector $v\in\RR^n$ we write $v_+ := v_1 + \dots + v_n$.

\begin{lemma}
    For any design matrix $A\in \ZZ^{d \times n}$ with $\mathbf{1}$ in its rowspan, the MLE $p^{\star}\in\cM_{A,c}$ for data $u = c_+^{-1}c$ is the point $p^{\star} = c_+^{-1}c$ itself.
\end{lemma}

\begin{proof}
From Theorem \ref{thm:Birch} it is enough to show that $u = c_+^{-1}c\in \cM_{A,c} \cap L_{A,u}$. Clearly we have $u \in  L_{A,u}$. Moreover, $c_+^{-1}c = \varphi_{A,c}(\mathbf{1}) \in \cM_{A,c}$.
\end{proof}

The observation above gives rise to the following algorithm. 
Here, we assume without loss of generality that $A$ takes the form $\begin{psmallmatrix}
    \mathbf{1} \\ A'
\end{psmallmatrix}$ for some $A'\in\ZZ^{(d-1)\times n}$.

\begin{algorithm}[H] 
\small
  \caption{Single-path-tracking algorithm for MLE of log-affine models}
  \label{alg:log_affine}
  \textbf{Input:} full-rank design matrix $A \in \ZZ^{d\times n}$ with $\mathbf{1}\in\mathrm{rowspan}(A)$ such that $\varphi_{A,c}$ has fibres $\CC^*$, normalised positive data $u\in \Delta_{n-1}$, positive scaling $c\in \RR^n_{+}$\\ 
  \textbf{Output:} maximum likelihood estimator $\theta^{\star}$ with $\varphi_{A,c}(\theta^{\star}) = p^{\star}$
  \begin{algorithmic}[1]
    \State $f\leftarrow \sum_{i=1}^n c_i \prod_{j=2}^{d} \theta_j^{a_{ji}}$
    \State set up the parametric polynomial system 
    \[
        F_t = \left\{ (A'u(t))_i f = u(t)_+ \theta_i \frac{\partial f}{\partial \theta_i}  \right\}_{i=2,\dots,n}
    \]
    with $u(t) = (1-t)c_+^{-1}c + tu$
    \State initialise start solution $\theta^{\star}(0) = \mathbf{1}$ for $t=0$
    \State track the solution $\theta^{\star}(t)$ to $F_t$ numerically as $t\to 1$
    \State \Return $\theta^{\star}(1)$
  \end{algorithmic}
\end{algorithm}

This algorithm is analogous to \cite[Theorem 38]{toricMLDegree}, where the authors choose a scaling $c$ for which $V_{A,c}$ has MLdeg equal to one, compute this MLE and then track the solution as $c$ is deformed to the intended scaling. In principle, one could also choose the scaling $c$ to be equal to the data $u$ for an easy start solution. This approach, as well as the one in the above algorithm, do not require $\mathrm{MLdeg}(V_{A,c})=1$. We present the method with a homotopy in the data for cohesion with the subsequent sections.
\begin{theorem}
    \label{thm:log_affine_algorithm}
    Algorithm \ref{alg:log_affine} is correct and returns the MLE.
\end{theorem}
\begin{proof}
    The correctness of the polynomial system used in step 2 of the algorithm follows from Birch's Theorem, see \cite[Proposition 7]{toricMLDegree}.
    At any time $t$ at the path, there exists a unique positive solution $\varphi_{A,c}(\theta(t))$, again  due to Birch's Theorem. It suffices to show that the Jacobian does not drop rank for any values of $u(t)$. Then, by the implicit function theorem, there is a small neighbourhood around $t$ where we have a local solution branch around $\theta(t)$. By uniqueness, these branches glue together to form a continuous path of the MLE. 
    Our score equations are exactly $A'(p(\theta)-u(t))=0$. Thus the Jacobian is
    \begin{align*}
        J &=A' \left(\frac{\partial p_i}{\partial \theta_j}\right)_{ij}
        =A' \, (a_{ij}p_j)_{ij} \text{ diag}\big(\theta_2^{-1}, \dots, \theta_d^{-1}\big)\\
        &=A' \text{ diag}(p_1,\dots,p_n) A'^{\top} \text{ diag}\big(\theta_2^{-1}, \dots, \theta_d^{-1}\big).
    \end{align*}
    Since $x^\top A' \diag(p_1,\dots,p_n)A'^\top x = \sum_{i=1}^n p_i ((A'^\top x)_i^2) > 0$, the Jacobian is full rank.
\end{proof}

\subsection{Experiments and comparison with IPS}
We compare Algorithm \ref{alg:log_affine} with an implementation of the Iterative Proportional Scaling (IPS) algorithm. IPS is a standard algorithm for MLE on log-affine models, see e.g.\ \cite[Algorithm 7.3.11]{sullivant2023algebraic}. We implemented both algorithms in \texttt{julia} using \texttt{HomotopyContinuation.jl} for the path-tracking and tested them on three different example classes: the rational normal scroll model, the Veronese model (representing a binomial random variable) and the hypercube (representing the independence model); see \cite{sullivant2023algebraic} for more details on the statistical interpretation of these models. The code can be found on our Zenodo page \cite{zenodo}.

The $d$-dimensional \emph{hypercube model} is given by the toric design matrix $A^{\rm hc}_d\in \ZZ^{(d+1)\times 2^d}$ with columns $\{0,1\}^d$ with a row of ones added to the top for homogenisation
\[
A^{\rm hc}_d = \begin{pmatrix}
 1 & 1& 1 & \dots& 1 & 1 & 1\\
0 & 1 &0& \dots& 1 & 1 & 1\\
0&0& 1&\dots & 1& 1 & 1\\
\vdots& & &\ddots &&  & \vdots\\
 0 & 0  &0& \dots& 0& 1& 1\\
0&0&0&\dots & 1 &  0 & 1\\
\end{pmatrix}.
\]
The \emph{rational normal scroll model} with parameters $d$ and $k$ (denoted RNS($d$,$k$)) is the model given by the toric design matrix $A^{\rm RNS}_{d,k}\in \ZZ^{(d+1)\times d(k+1)}$ \[
A^{\rm RNS}_{d,k} = \begin{pmatrix}
1 & \dots & 1 & 0 & \dots & 0 & \dots & 0 & \dots & 0 & 0 & \dots & 0\\
0 & \dots & 0 & 1 & \dots & 1 & \dots & 0 & \dots & 0 & 0 & \dots & 0\\
\vdots & \ddots & \vdots & \vdots & \ddots & \vdots  & \ddots & \vdots & \ddots & \vdots & \vdots & \ddots & \vdots\\
0 & \dots & 0 & 0 & \dots & 0 & \dots & 1 & \dots & 1 & 0 & \dots & 0\\
0 & \dots & 0 & 0 & \dots & 0 & \dots & 0 & \dots & 0 & 1 & \dots & 1\\
0 & 1\dots & k & 0 & 1\dots & k & \dots &0 & 1\dots & k & 0 & 1\dots & k
\end{pmatrix}.
\]
    
Finally, for the \emph{Veronese model} of dimension $d$ and degree $k$ we take the $d\times \binom{d+k}{k}$-matrix $A^V_{d,k}$ whose columns consist of all $(d-1)$-dimensional non-negative integer vectors with coordinate sum at most $k$, and a row of ones added to the top.

We record the runtimes of the two algorithms in Table \ref{tab:log-affine} below. The timings are obtained as an average of 10 runs for random data on the models with all-ones scaling. All computations were performed on a laptop with an IntelCore i7 processor at 2.10 GHz and with 16 GB RAM. The SPT method performs faster than IPS in every instance tested.

\begin{table}[b]
    \centering
    \begin{tabular}{c|c|c} 
   Model & SPT time (in ms) & IPS time (in ms)\\ 
  \hline
   RNS(5,5) & 0.386 & 80.1 \\ 

  RNS(10,10) & 1.30 & 1210 \\ 

  RNS(15,15) & 2.13 & 4010\\ 

   RNS(20,20) & 6.76 & 15200 \\ 

  Veronese(2,50) & 0.368 & 9.27 \\

  Veronese(2,100) & 0.755 & 19.0\\ 

    5-dim hypercube &  0.137 & 10.1 \\ 

  10-dim hypercube &  3.17 & 1220  \\ 
\end{tabular}
    \caption{Running times for MLE on different models for our single-path-tracking (SPT) algorithm compared to iterative proportional scaling (IPS).}
    \label{tab:log-affine}
\end{table}

\begin{remark}
    We also tried our implementations on Veronese(2,200) and larger, however, for these larger values our version of IPS fails. This may be a result of the fact that some of the entries of the normalised data vector are close to zero. The single-path-tracking method still succeeded (tested up to Veronese(2,1000)).
\end{remark}

\section{Linear entropic covariance models}
\label{sec:entropic_covariance}
In \cite{zwiernik2025entropic} Zwiernik provides a unifying theory to study convergence properties of various problems including maximum likelihood estimation of linear concentration models, dual maximum likelihood estimation of linear covariance models and minimisation of the quantum relative entropy to quantum exponential families. All of these problems can be phrased as a minimisation of the Bregman divergence to a model that is defined by the gradient of an entropy-like function. This is exactly the setting captured by linear entropic covariance models. We shall present our method for the broad subclass where the entropy function is an analytic spectral function. 

We first discuss the prerequisites from \cite{zwiernik2025entropic} relevant to our method. Let $\Conv(\SS_+^n)$ be the space of convex functions on the cone of symmetric positive definite matrices $\SS_+^n$. Let $\Cconv$ denote the convex functions on $\SS_+^n$ that are lower semi-continuous.
\begin{definition} The set $\cE^n$ of entropy-like functions consists of all functions $F\,:\, \SS^n_+\to\RR\cup\{\infty\}$ with the properties
    \begin{enumerate}
        \item $F \in \Cconv$; 
            \item $\mathrm{int}(\dom(F))= \SS_+^n$;
        \item $F$ is strictly convex and differentiable on $\SS_+^n$.
    \end{enumerate}
\end{definition}
Important examples of entropy functions are $F(\Sigma) = -\log\det\Sigma$ (Gaussian entropy) and $F(\Sigma) = -\tr(\Sigma - \Sigma\log\Sigma)$ (von Neumann entropy). We now define the central object of study: the linear entropic covariance model.
\begin{definition}
    Fix an affine subspace $\cL$ and an entropy-like function $F\in \cE^n$. The corresponding \emph{linear entropic covariance model} is \[
    \cM_{F}(\cL)=\{\Sigma \in \SS_+^n \,\colon\, \nabla F(\Sigma) \in \cL\}.
    \]
\end{definition}
Let $\LL^n_+$ denote the image of the gradient, $\LL_+^n:= \nabla F(\SS_+^n)$.
Throughout we assume $\cM_F(\cL)$ to be nonempty, i.e.\ $\LL_+^n\cap \cL \neq \emptyset$. 

\begin{example}
    Let $F(\Sigma)=-\log\det\Sigma$ and let $\cL$ be a linear subspace. Then $\nabla F = -\Sigma^{-1}$ so $\cM_F(\cL)$ is the \emph{linear concentration model} corresponding to $\cL$ \cite{sturmfels2010multivariate}.
\end{example}

\subsection{The Bregman estimator}
We shall now use the convex geometric properties of linear entropic covariance models to study the \emph{Bregman estimator}. Analogously to how the MLE is the minimiser of the Kullback--Leibler divergence, we define the Bregman estimator to be the minimiser of the \emph{Bregman divergence}
\begin{equation}
\label{BregDiv}
D_F(S,\Sigma)=F(S)-F(\Sigma) - \langle\nabla F (\Sigma),S-\Sigma\rangle, \quad  \Sigma,S\in \SS_+^n,\end{equation}
where we use the Hilbert--Schmidt inner product $\langle A,B\rangle = \tr AB$. Note that $D_F(S,\Sigma)\geq 0$ by properties of convex functions.

\begin{definition}
    Fix a model $\cM_F(\cL) \subseteq \SS^n_+$ and a sample covariance matrix $S_0 \in \SS^n_+$. The \emph{Bregman estimator} (if it exists)  is the global minimiser 
    \[
        \Hat{\Sigma} = \underset{\Sigma\in\cM_F(\cL)}{\argmin} D_F(S_0,\Sigma).
    \]
\end{definition}

The following theorem appeared in \cite[Theorem 3.7]{zwiernik2025entropic} and provides a way to compute Bregman estimators, analogously to Birch's Theorem \ref{thm:Birch} for log-affine models.
\begin{theorem}
\label{thm:Entropic_Uniqueness}
    Suppose $\LL_+^n$ is open and $S_0 \in \SS_+^n$. Then the minimiser $\Hat{\Sigma}$ of \eqref{BregDiv}, if it exists, is uniquely given by the pair $(\Hat{\Sigma},\Hat{L})\in \SS_+^n \times \LL_+^n$ where $\Hat{L}=\nabla F( \Hat{\Sigma})$ satisfies 
    \begin{equation}
        \label{eq:crit_equs_entropic}
        \Hat{L}\in \cL, \text{ and } \Hat{\Sigma}-S_0\in \cL^{\perp}.
    \end{equation}
\end{theorem}
The above theorem only gives uniqueness whereas Birch's Theorem also guarantees existence. With another small condition on $F$ we can also get existence of this solution.

\begin{definition}
    A function F $\in\cE^n$ is \emph{essentially smooth} if $\|\nabla F(\Sigma_k)\|_F \rightarrow \infty$ whenever $(\Sigma_k)_k \in \SS^n_+$ is a sequence converging to the boundary $\partial \SS^n_+$.
\end{definition}

\begin{theorem}[{\cite[Theorem 3.12]{zwiernik2025entropic}}]
\label{EntropicExistence}
    Suppose F $\in \cE^n$ is essentially smooth. Then the optimum in $\eqref{BregDiv}$ exists if and only if the orthogonal projection of $S_0$ to $\cL$ lies in the orthogonal projection of $\SS^n_+$ to $\cL$. In particular, if $S_0\in \SS_+^n$ the Bregman estimator exists.
\end{theorem}

\begin{example}
    The function $F(\Sigma)=-\log\det \Sigma$ is essentially smooth: if $\lim_{k\to\infty}\Sigma_k\in \partial \SS_+^n$, one of the eigenvalues of $\Sigma_k$ is converging to zero and thus $\|\nabla F(\Sigma_k)\|_F \rightarrow \infty$.
\end{example}

The following fact will be useful later.

\begin{lemma}
    \label{lem:LL_convex}
    If $F\in \cE^n$ is essentially smooth, then $\LL^n_+$ is convex.
\end{lemma}

\begin{proof}
    The convex conjugate of $F$ is 
    \[
    F^*(L)=\sup_{\Sigma \in \SS^n_+}\{ \langle\Sigma,L\rangle -F(\Sigma) \}.
    \]
    Under the hypothesis of $F$ being essentially smooth, by \cite[Proposition 3.11]{zwiernik2025entropic}, $\LL^n_+ = \mathrm{int}\,\mathrm{dom}(F^*)$. Since $F^*$ is convex, its domain is convex as well.
\end{proof}

\subsection{Analytic spectral functions}
We now assume that the entropy takes the form $F(\Sigma)=\tr\phi(\Sigma)$ where $\phi$ is an analytic function on $\RR_+$ applied to the eigenvalues of $\Sigma$. Such $F$ is called an \emph{analytic spectral function}. 
For the remaining part of the section we assume $\phi''(s)>0$ for all $s>0$.

\begin{theorem}[{\cite[Theorem 6.2.28]{Horn_Johnson_1991}}]
    Let $f$ be an analytic function on a simply connected domain $D \subseteq \CC$, and let $A\in\CC^{n\times n}$ be a matrix with all eigenvalues contained in $D$. Then
    \[f(A)=\frac{1}{2\pi i}\oint_{\Gamma}f(z)(z\Id_n-A)^{-1}\d z,\]
    where $\Gamma$ is a positively oriented, piecewise smooth simple closed curve of finite length strictly containing the eigenvalues of $A$ in its interior. 
\end{theorem}
This gives us the following corollary.
\begin{corollary}
    \label{cor:diff_matrix_integral}
    Let $A(t)\in\CC^{n\times n}$ be differentiable with respect to $t$, and let $f$ be an analytic function on a domain $D\subseteq \CC$ including all possible eigenvalues of $A(t)$ in some interval $t\in (a,b)\subseteq \RR$. Then, for all $t\in(a,b)$, we have
    \[
    \frac{\d f(A(t))}{\d t}=\frac{1}{2\pi i}\oint_{\Gamma}f(z)(z\Id_n-A(t))^{-1}\frac{\d A(t)}{\d t}(z\Id_n-A(t))^{-1}\d z.
    \]
\end{corollary}
\begin{proof}
    Follows immediately from the formula for the derivative of a matrix inverse.
\end{proof}

\begin{lemma}
    If f $\colon \RR_+\rightarrow\RR$ is analytic with nowhere-zero derivative, then it is invertible and its inverse is analytic on $f(\RR_+)$.
\end{lemma}
\begin{proof}
    Analyticity is a local property so we may look at a single point $x_0\in \RR_+$ where $f$ agrees with a power series $\sum_{k\geq 0}a_k(x-x_0)^k$ in some (real) open neighbourhood of $x_0$. This power series is absolutely convergent here so we may extend it to a complex power series which is convergent in some complex neighbourhood around $x_0$. This is a holomorphic function with nowhere-zero derivative at $x_0$ and is thus invertible with holomorphic (and thus analytic) inverse $\sum_{k\geq 0}b_k (z-f(x_0))^k$ by the complex inverse function theorem. Thus, $f$ has real analytic inverse $\sum_{k\geq 0}b_k(x-f(x_0))^k$ in an open neighbourhood of $f(x_0)$. 
\end{proof}
Thus, if $F(\Sigma) = \tr \phi(\Sigma)$ and $\phi''>0$, then the inverse of $\phi'$, $(\phi^*)'$, must also be analytic. For ease of notation, we denote $\psi :=(\phi^*)'$. Note that if $\lambda$ is an eigenvalue of $L\in\LL^n_+$, then $\psi(\lambda) \in \RR_+$ as $\nabla F^*$ is an isomorphism on $\SS_+^n$.

\begin{example}
    In Section \ref{sec:BMT} we take $F(K) = -\log \det K$, where $K\in \SS^n_+$ is a precision matrix. This is a spectral function with $\phi(x) = -\log x$, satisfying $\phi'' > 0$. We also have $\psi(x) = -x^{-1}$, so $L = -K^{-1} = -\Sigma$ and data $U = S^{-1}$.

    If $F(\Sigma)=-\tr(\Sigma-\Sigma \log \Sigma)$ then $-F$ is the von Neumann entropy. For this choice of entropy we have $\nabla F =\log\Sigma$, $F^*(L)=\tr(e^L)$ and  $\psi(L)=e^L$.
\end{example}

The next statement is the theoretical foundation of Algorithm \ref{alg_EntrCovar} and guarantees that we can track a solution of the score equations \eqref{eq:crit_equs_entropic} without encountering a singular solution. 

\begin{theorem}
\label{thm:EntropicJacobian}
    Assume $\phi''(s) > 0$ for all $s>0$. Then for any $S,\,\Sigma\in\SS_+^n$, the Jacobian of the system given by \eqref{eq:crit_equs_entropic} is full rank.
\end{theorem}
\begin{proof}
    Let $\{B_i \,:\, i=1,\dots,d\}$ be a (symmetric) basis for $\cL$. Our score equations are $\tr(B_i(\psi(L(\theta)-S))=0$ for all $i=1,\dots,d$, where $L(\theta) = \sum_{i=1}^d \theta_i B_i$. We can extend $\psi$ to an analytic function on a domain of $\CC$, then from Corollary \ref{cor:diff_matrix_integral}
    \begin{align*}
        J_{ij}&=\frac{\partial}{\partial\theta_j}\text{tr}(B_i(\psi(L(\theta))-S)) =\frac{\partial}{\partial\theta_j}\text{tr}(B_i\psi(L(\theta)))\\
        &=\text{tr}\left(B_i\frac{1}{2\pi i}\oint_{\Gamma}\psi(z)(z\Id_n-L(\theta))^{-1}B_j(z\Id_n-L(\theta))^{-1}\d z\right),
    \end{align*}
  where $\Gamma$ contains all eigenvalues of $L(\theta)$ in its interior. Therefore, we have
  \begin{align*}
      x^\top J x & =\sum_{i,j}x_ix_j\text{tr}\left(B_i\frac{1}{2\pi i}\oint_{\Gamma}\psi(z)(z\Id_n-L)^{-1}B_j(z\Id_n-L)^{-1}\d z\right) \\
      & =\frac{1}{2\pi i}\oint_{\Gamma}\psi(z)\text{tr}((M(z\Id_n-L)^{-1})^2) \d z,
  \end{align*}
where $M=\sum_ix_iB_i$ is a real symmetric matrix and $\Gamma$ is a simple closed curve of finite length within the domain on which $\psi$ is analytic with all eigenvalues of $L$ inside. We show positivity of this integral using the residue theorem. 
First, let $L=UDU^\top$ with eigenvalues $\lambda_1,\dots,\lambda_n$, and denote $N = U^\top MU$, then 
\[
    \tr((M(z\Id_n-L)^{-1})^2)=\tr((N(z\Id_n-D)^{-1})^2)= \sum_{i,j=1}^n \frac{N_{ij}^2}{(z-\lambda_i)(z - \lambda_j)}.
\] 
In particular, the poles of the integrand are the eigenvalues of $L$. 
Let us define
\[
    \psi^{[1]}(a,b) := \begin{cases}
        \frac{\psi(a) - \psi(b)}{a-b} & \text{ if } a\neq b,\\
        \psi'(a) & \text{ if } a=b.\\
    \end{cases}
\]
Then by the residue theorem we get
\[
    x^\top Jx = \sum_{i,j=1}^n \psi^{[1]}(\lambda_i,\lambda_j) N_{ij}^2.
\]
Note that by the assumption $\phi''(s)>0$, one has $\psi'(s) = \phi''(\psi(s))^{-1} > 0$ for all $s\in \phi'(\RR_+)$. In particular, $\psi^{[1]}(a,b)>0$ for $a,b>0$, and hence $x^\top Jx > 0$, so $J$ is positive definite.
\end{proof}

With this information at hand we present the following algorithm. It can be implemented in any homotopy continuation package. If $\psi$ is rational, the homotopy can be implemented using \texttt{HomotopyContinuation.jl}. However, current methods do not allow this for arbitrary analytic functions with pre-existing methods (though it is in principle possible).

\begin{algorithm}[H] 
\small
  \caption{Single-path-tracking algorithm for entropic covariance models}
  \label{alg_EntrCovar}
  \textbf{Input:} Essentially smooth analytic spectral function $F\in \mathcal{E}^n$ satisfying $F(\Sigma)=\tr \phi(\Sigma))$ with $\phi''(s)>0$ for all $s>0$; $\psi=(\phi^*)'$; linear space $\cL$; sample matrix $S\in \SS_+^n$; start solution $L_0\in \cL\cap \LL^n_+$\\ 
  \textbf{Output:} Bregman estimator on $\cM_F(\cL)$ for data $S$
  \begin{algorithmic}[1]
    \State $\{B_1,\dots,B_d\}\leftarrow$ basis of $\cL$
    \State setup the parametric square system of equations
    \[F_t =\{\langle B_i, \psi(L)- S(t) \rangle = 0 \text{ for all } i=1,\dots,d \}\]
    with variables $x = (x_{i})_{i=1}^d$ and $t$, $L=\sum_{i=1}^d x_iB_i$ and $S(t)=(1-t)S_0+tS$, where $S_0 = \psi(L_0)$ are the start parameters
    \State $x(0)\leftarrow$ such that $\sum_{i=1}^d x_i(0)B_i = L_0$  
    \State track $x(t)$ starting at $x(0)$ as $t\to 1$
    \State \Return $\hat{\Sigma} = \psi(L_1)$
  \end{algorithmic}
\end{algorithm}

\begin{theorem}
    \label{thm:spt_alg_correct}
    Algorithm \ref{alg_EntrCovar} correctly returns the Bregman estimator.
\end{theorem}

\begin{proof}
    The straight line homotopy from $S_0$ to $S$ does not leave the cone of positive definite symmetric matrices and thus from Theorems \ref{thm:Entropic_Uniqueness} and \ref{EntropicExistence} we know that for all values of $t$ the Bregman estimator is the unique point in $\LL_+^n$  satisfying the equations given in \eqref{alg_EntrCovar}. It suffices to show that our solution cannot leave the cone as it is tracked. By our existence and uniqueness theorems this can only happen if two solution paths collide but if this were to occur the Jacobian would drop rank and by Theorem \ref{thm:EntropicJacobian} this cannot happen.
\end{proof}

\section{Model selection: path-tracking in the Grassmannian}
\label{sec:model_selection}

In practice, the exact structure of the model is often unknown, leading to the problem of model selection. Suppose we restrict to the model family of linear entropic covariance models $\cM_F(\cL)$ with fixed $F$ but unknown linear space $\cL\subseteq \SS^n$ of fixed dimension $d$. 
Moreover, assume that we have a finite (but potentially very large) set of candidate linear spaces $\fL$ at hands. For example, $\fL$ could consist of the linear spaces corresponding to Brownian motion trees with a fixed number of internal vertices and a fixed set of leaves, see Subsection \ref{subsec:tree_inference}.
Given data $S\in\SS^n_+$, the objective is then to solve the problem
\begin{equation}
    \label{eq:find_best_L}
    \hat{\cL} = \underset{\cL\in\fL}{\mathrm{argmin}}~ D_F(S, \hat{\Sigma}(\cL)),
\end{equation}
where $\hat{\Sigma}(\cL)$ is the Bregman estimator for the model $\cM_F(\cL)$ and data $S$.

A natural approach to problem \eqref{eq:find_best_L} is via a Metropolis--Hastings search \cite{Hastings1970}. Starting from a certain linear space $\cL\in\fL$ we randomly pick a proposal $\cL'\in\fL\setminus\{\cL\}$ from a given set of ``moves'' $M(\cL)\subseteq \fL\setminus \{\cL\}$ between the linear spaces. The number of available moves $|M(\cL)|$ is typically much smaller than $|\fL|$ so that a uniform choice from the set of moves is feasible. We then need to compare a score between $\cL$ and $\cL'$; in our case, this is
\[
    \alpha = \exp(\lambda (D_F(S, \hat{\Sigma}(\cL)) - D_F(S, \hat{\Sigma}(\cL')))) \frac{q(\cL\,|\,\cL')}{q(\cL'\,|\,\cL)}, 
\]
for some scaling parameter $\lambda > 0$. Here, $q(\cL'\,|\,\cL)$ is the probability of proposing $\cL'$ conditioned on current state being $\cL$. Assuming $\cL'$ is drawn uniformly from $M(\cL)$, we have $q(\cL'\,|\,\cL) = |M(\cL)|^{-1}$.
One then draws a number $u$ from $\mathrm{Unif}([0,1])$: if $u<\alpha$ the move is accepted (in particular, a move is always accepted if it lowers the Bregman divergence), if $u > \alpha$ the move is rejected and one starts with a new proposal. This process is repeated until some stopping criterion is satisfied, e.g.\ a certain number of iterations is reached.

The key step is thus to recompute the Bregman estimate $\hat{\Sigma}(\cL')$ for a proposal $\cL'$. 
Of course, the Bregman estimate can be recomputed using Algorithm \ref{alg_EntrCovar}. However, here we propose starting from $\hat{\Sigma}(\cL)$ and tracking $\hat{\Sigma}$ as $\cL$ is moved to $\cL'$ inside the Grassmannian $\Gr(d, \SS^n)$. For suitable choices of local moves, such homotopies may lead to shorter paths and a more efficient algorithm, see Section \ref{subsec:tree_inference} where we apply this idea to tree inference of Brownian motion tree models.
Homotopies along geodesics in the Grassmannian have recently been revisited in numerical algebraic geometry in \cite{breiding2026numerical}.

The main obstacle is that for an arbitrary path $\cL_t$ there might exist some $t\in (0,1)$ such that the model becomes infeasible, i.e.\ $\cL_t \cap \LL^n_+ =\emptyset$. We show that we can always construct a path through feasible models.

\begin{proposition}
    \label{prop:feasible_path}
    Let $\cL_0$ and $\cL_1$ be two linear subspaces of $\SS^n$ of dimension $d$ with $\cL_i\cap \LL_+^n\neq\emptyset$ for $i=0,1$. Then there exists a smooth path $t\mapsto \cL_t\in \Gr(d,\SS^n)$ such that $\cL_t\cap \LL_+^n\neq\emptyset$ for all $t\in [0,1]$.
\end{proposition}

\begin{proof}
    If $0\in \LL^n_+$, the statement holds trivially since every linear space is feasible. Assume $0\notin \LL^n_+$. We explicitly construct a path with the desired property. Since $\LL^n_+$ is convex by Lemma \ref{lem:LL_convex}, there exists a linear form $\ell$ such that $\ell(X) > 0$ for all $X\in\LL^n_+$. Let $H$ be the hyperplane $H = \ker \ell$, and let $W_i = \cL_i \cap H$ for $i=0,1$. Then $\cL_i = \langle X_i\rangle \oplus W_i$, where $X_i$ is any element in $\cL_i \cap \LL^n_+$, for $i=0,1$. Choose any smooth path $W_t$ between $W_0$ and $W_1$ in $\Gr(d-1, H)$, e.g.\ their geodesic, and set $X_t := (1-t)X_0 + tX_1$. Since $\LL^n_+$ is convex, $X_t\in\LL^n_+$ for all $t\in[0,1]$. Then $\cL_t := \langle X_t\rangle \oplus W_t$ is a path with the desired property. 
\end{proof}
Note that the linear form $\ell$ only needs to be precomputed once for a fixed $F$. Moreover, if $0\in\LL^n_+$, every linear space is feasible and the path constructed above can be replaced by the geodesic. Proposition \ref{prop:feasible_path} gives then rise to  Algorithm \ref{alg_EntrInfer} for model selection within the family $\fL$ of linear spaces. The algorithm does not guarantee selection of the best model, but it serves as a heuristic that can be used in practice.

\begin{algorithm}[!ht]
\small
  \caption{Model inference for entropic covariance models}
  \label{alg_EntrInfer}
  \textbf{Input:} essentially smooth analytic spectral function $F\in \mathcal{E}^n$ satisfying $F(\Sigma)=\tr \phi(\Sigma)$ with $\phi''(s)>0$ for all $s>0$; sample matrix $S\in \SS_+^n$; a family of feasible linear spaces $\fL$  with $\cL\cap\LL^n_+\neq\emptyset$ for all $\cL\in\fL$; initial linear space $\cL_0\in\fL$; for each $\cL\in\fL$ a finite number of allowed moves $M(\cL)\subseteq\fL$; desired number of iterations $I$; probability scaling parameter $\lambda >0$ \\ 
  \textbf{Output:} $(\cL,\hat{\Sigma})$ where $\cL\in\fL$ is a linear space whose Bregman estimator $\hat{\Sigma}$ for $\cM_F(\cL)$ has low Bregman divergence $D_F(S, \hat{\Sigma})$
  \begin{algorithmic}[1]
    \State $\ell\leftarrow$ linear form such that $\ell(X)>0$ for all $X\in\LL^n_+$
    \State numIterations $\leftarrow 1$
    \State $(\cL_{\text{best}}, \Sigma_{\text{best}}) \leftarrow (\cL_0,\hat{\Sigma}^{(0)})$ where $\hat{\Sigma}^{(0)}$ is computed via Algorithm \ref{alg_EntrCovar}
    \State $(\cL, \hat{\Sigma}) \leftarrow (\cL_0, \hat{\Sigma}^{(0)})$
    \State $\cB_{\cL} \leftarrow \{B_1,\dots,B_d\}$ a basis of $\cL$ such that $\ell(B_1) > 0$ and $\ell(B_i) = 0$ for $i=2,\dots,d$
    \While{numIterations $\leq I$}
        \State $\cL' \leftarrow$ uniform choice from $M(\cL)$
        \State $\cB_{\cL'} \leftarrow \{B'_1,\dots,B'_d\}$ a basis of $\cL'$ such that $\ell(B'_1) > 0$ and $\ell(B'_i) = 0$ for $i=2,\dots,d$
        \State setup the parametric square system of equations
            \[F_t =\{\langle B_i(t), \psi(L(t))- S \rangle = 0 \text{ for all } i=1,\dots,d \}\]
        with variables $x = (x_{i})_{i=1}^d$ and $t$, $L=\sum_ix_iB_i(t)$ and $B_i(t)$ as follows: $B_1(t) = (1-t)B_1 + tB'_1$, and $B_i(t)$ for $i\geq 2$ is following the geodesic in $\Gr(d-1,\ker\ell)$ between $\langle B_2,\dots,B_d \rangle$ and $\langle B'_2,\dots,B'_d \rangle$
        \State $x(0) \leftarrow $ such that $\sum_{i=1}^{d} x_i(0)B_i(0) = \nabla F(\hat{\Sigma})$
        \State $\hat{\Sigma}' \leftarrow \psi(L(1))$ path-tracking result of $F_t$ as $t\to 1$ with start solution $x(0)$ 
        \If{$D_F(S,\hat{\Sigma}') < D_F(S, \Sigma_{\text{best}})$}
        \State $(\cL_{\text{best}}, \Sigma_{\text{best}}) \leftarrow (\cL',\hat{\Sigma}')$
        \EndIf
        \State $\alpha \leftarrow \exp(\lambda(D_F(S,\hat{\Sigma})-D_F(S,\hat{\Sigma}')))\frac{|M(\cL)|}{|M(\cL')|}$
        \State $u \leftarrow \mathrm{Unif}([0,1])$
        \If{$u < \alpha$}
            \State $(\cL,\hat{\Sigma}) \leftarrow (\cL', \hat{\Sigma}')$
            \State $\cB_{\cL} \leftarrow \cB_{\cL'}$
        \EndIf
        \State numIterations $\leftarrow$ numIterations $+1$
    \EndWhile
    \State\Return $(\cL_{\text{best}}, \Sigma_{\text{best}})$
\end{algorithmic}
\end{algorithm}

Indeed, the algorithm correctly returns the linear space with the lowest Bregman divergence $D_F(S,\hat{\Sigma})$ among all linear spaces that were visited: nonsingularity of the Jacobian follows from the same argument as in Theorem \ref{thm:EntropicJacobian}. In Section \ref{subsec:tree_inference} we apply Algorithm \ref{alg_EntrInfer} to tree inference in Brownian motion tree models.

\section{Brownian motion tree models}
\label{sec:BMT}

In this section we explain a special case of our methods developed in the previous section, where the statistical models are Brownian motion tree (BMT) models. These models, introduced by Felsenstein \cite{felsenstein1973maximum}, are families of multivariate Gaussian distributions and play a prominent role in evolutionary biology. BMT models are linear covariance models, i.e.\ a probability distribution in the model is represented by a covariance matrix $\Sigma$ which is constrained to a linear space $\cL_T$. This linear space is determined by a tree $T$ as follows.\par
Let $T$ be a rooted tree with $n+1$ leaves labelled as $0,1,\dots,n$ with root $0$, edges directed away from $0$, and no vertex with total degree two. From now on, we might simply write \emph{tree} to mean a rooted tree with the above vertex labelling and edge direction. We write $V_T$ to denote the non-root vertices of $T$. A vertex $v\in V_T$ is called a descendant of $u\in V_T$ if there exists a directed path from $u$ to $v$ in $T$. We denote by $\de(u)$ the set of vertices that are descendants of $u$. 
The descendants of $u$ that are adjacent to $u$ are the children of $u$, denoted $\ch(u)$.
Let $\leq$ be any total ordering of the vertices $V_T$ that is compatible with the partial ordering given via the set inclusions $\de(v)\subseteq \de(u)$. For two vertices $u,v\in V_T$, their \emph{least common ancestor} is 
\[
    \lca(u,v) = \min \{ w\in V_T \,:\, \{u,v\} \subseteq \de(w) \}.  
\]
We can then define the linear space of symmetric matrices $\cL_T$ as
\[
    \cL_T := \left\{ \Sigma = (\sigma_{ij})_{ij} \in \SS^n \,:\, \sigma_{ij} = \sigma_{kl} \text{ if } \lca(i,j) = \lca(k,l) \right\},
\]
where $\SS^n$ denotes the set of real symmetric $n\times n$ matrices.

\begin{figure}
    \centering
    \begin{minipage}[b]{0.49\linewidth}
        \centering
        \begin{tikzpicture}[
    thick,
    vertex/.style={circle, fill=gray!20, font=\tiny},
    leaf/.style={circle, fill=cb-yellow, font=\tiny}
]
    \node[leaf]   (l0) at (0,0)   {$0$};
    \node[vertex] (v7) at (0,-1)  {$7$};
    \node[vertex] (v6) at (-1,-2) {$6$};
    \node[vertex] (v5) at (-2,-3) {$5$};
    \node[leaf]   (l1) at (-3,-4) {$1$};
    \node[leaf]   (l2) at (-1,-4) {$2$};
    \node[leaf]   (l3) at (0,-3)  {$3$};
    \node[leaf]   (l4) at (1,-2)  {$4$};

    \draw[cb-green] (l0)--(v7)--(v6)--(v5);

    \draw[cb-green,->] (v5)--(l1);
    \draw[cb-green,->] (v5)--(l2);
    \draw[cb-green,->] (v6)--(l3);
    \draw[cb-green,->] (v7)--(l4);
\end{tikzpicture}
        \caption{The 3-regular caterpillar tree
                 with four non-root leaves.}
        \label{fig:regcattree}
    \end{minipage}\hfill
    \begin{minipage}[b]{0.49\linewidth}
        \[
        \begin{pmatrix}
            t_1 & t_5 & t_6 & t_7 \\
            t_5 & t_2 & t_6 & t_7 \\
            t_6 & t_6 & t_3 & t_7 \\
            t_7 & t_7 & t_7 & t_4
        \end{pmatrix}
        \]
        \caption{The associated linear space of symmetric matrices with $t_i\in\RR$ for $i=1,\dots,7$.}
        \label{fig:matrix}
    \end{minipage}
\end{figure}

\begin{example}
    For the tree $T$ depicted in Figure \ref{fig:regcattree}, $\cL_T$ is the seven-dimensional space consisting of all real symmetric matrices of the form shown in Figure \ref{fig:matrix}.
\end{example}

\begin{definition}
    The \emph{Brownian motion tree (BMT) model} $\cM_T$ associated to $T$ is the set of all multivariate Gaussian distributions with zero mean and covariance matrix $\Sigma \in \cL_T \cap \SS^n_+$.
\end{definition}

\begin{remark}
    We are here considering the \emph{unrestricted} BMT model, i.e.\ we do not impose further positivity constraints on edge variances. If one wishes to impose these further conditions, one could apply our path-tracking method iteratively on fixed sets of constraints. 
\end{remark}

\subsection{Dual MLE}

Given samples $X_1,\dots,X_N\in \RR^n$, we form the sample covariance matrix
$
    S = \frac{1}{N} \sum_{i=1}^N X_i X_i^\top.
$
By construction, $S$ is positive semidefinite. We assume that $S$ is full-rank (in particular $N\geq n$) and thus $S\in\SS^n_+$. It is well-known (see e.g.\ \cite{zwiernik2017maximum}) that the log-likelihood function is given, up to an additive constant, by
\[
    \ell \colon \cM_T \to \RR,\quad \ell(\Sigma) = -\frac{N}{2} \log \det \Sigma - \frac{N}{2} \tr (S\Sigma^{-1}).
\]
In the following we will also drop the factor $\tfrac{N}{2}$ in $\ell$. A maximum likelihood estimate (MLE) $\Sigma^\star$ for data $S$ is a maximiser of $\ell$. Under the assumption that $S\in\SS^n_+$, an MLE exists by \cite[Proposition 5]{zwiernik2017maximum}. Equivalently, $\Sigma^\star$ is a minimiser of the Kullback--Leibler divergence
\begin{equation}
    \label{eq:min_KL}
    \Sigma^\star = \underset{\Sigma \in \cM_T}{\argmin}~ D_{\rm KL} (S,\Sigma),
\end{equation}
where the Kullback--Leibler (KL) divergence between two mean-centred $n$-dimensional Gaussian distributions $\cN(0,\Sigma_1)$ and $\cN(0,\Sigma_2)$ is given by
\begin{equation}
    \label{eq:KL_div_Gaussian}
    D_{\rm KL}(\Sigma_1,\Sigma_2) = \frac{1}{2} \left( \tr(\Sigma_2^{-1}\Sigma_1) - n + \log \left( \frac{\det \Sigma_2}{\det \Sigma_1} \right) \right).
\end{equation}
The optimisation problem \eqref{eq:min_KL} is highly nonconvex and can have different local minima and saddle points \cite{sturmfels2020estimating}. It is therefore often preferred to solve the \emph{dual problem} by switching the roles of $S$ and $\Sigma$ in the KL divergence, i.e.\ to solve
\[
    \Sigma_\star = \underset{\Sigma \in \cM_T}{\argmin}~ D_{\rm KL} (\Sigma,S).
\]
This amounts to maximising the (normalised) \emph{dual log-likelihood} function
\[
    \ell^\vee \colon \cM_T \to \RR,\quad \ell^\vee(\Sigma) = \log\det\Sigma - \tr(U\Sigma),
\]
where $U=S^{-1}$ is the inverse sample covariance matrix. Since this function is strictly concave on $\SS^n_+$ and approaches $-\infty$ on the boundary, the \emph{dual MLE} $\Sigma_\star$ exists uniquely. It is the Bregman estimator $\Sigma_\star = \hat{\Sigma}$ for the entropic covariance model $\cM_{F}(\cL_T)$ with $F(\Sigma) = -\log\det\Sigma$. Its statistical relevance stems from the fact that the dual MLE is a consistent, asymptotically normal and first-order efficient estimator \cite{christensen1989statistical}. Moreover, in Subsection \ref{subsec:dual_to_primal} we will explain how the dual MLE can be used as an initialisation to compute the primal MLE via gradient ascent. The following is a special case of the results in Section~\ref{sec:entropic_covariance}, and can also be found in \cite[Proposition 3.3]{sturmfels2020estimating} or \cite[Corollary 2.2]{sturmfels2010multivariate}.

\begin{theorem}
    \label{thm:BMT_intersect_LSSM}
    For a full-rank sample covariance matrix $S$ with inverse $U$, the critical points of the dual log-likelihood function are the points in the intersection
    \begin{equation}
        \label{eq:BMT_intersect_LSSM}
        (U + \cL_T^{\perp}) \cap \cL_T^{-1},
    \end{equation}
    where $\cL_T^{-1} = \{\Sigma^{-1} \,:\, \Sigma \in \cL_T,~ \det\Sigma\neq 0\}$. If one further intersects with the space $\SS^n_+$ of positive definite matrices,
    \[
        (U + \cL_T^{\perp}) \cap \cL_T^{-1} \cap \SS^n_+ = \{\Sigma_\star^{-1}\},
    \]
    the intersection consists of a single point $K_\star = \Sigma^{-1}_\star$ which is the inverse of the dual MLE.
\end{theorem}

This result is the basis for the single-path-tracking algorithm to compute the dual MLE. Note that for any tree $T$, there exists a ``trivial'' start pair of sample covariance and dual MLE: for $S_0 = U_0 = \Id_n$, the dual MLE is $\Sigma_\star^{(0)} = \Id_n$ since the identity matrix is contained in any BMT model. The following algorithm is the specialisation of Algorithm~\ref{alg_EntrCovar} to BMT models. Correctness of the algorithm follows from Theorem~\ref{thm:spt_alg_correct} once we notice that the Lyapunov equation $\Sigma K + K \Sigma = 2\Id_n$ has a unique solution $K = \Sigma^{-1}$ if restricted to positive definite matrices.

\begin{algorithm}[H] 
\small
  \caption{Single-path-tracking algorithm for dual MLE of BMT models}
  \label{alg:BMT_dual_MLE}
  \textbf{Input:} rooted tree $T$, sample covariance matrix $S\succ 0$ with inverse $U = S^{-1}$\\ 
  \textbf{Output:} dual maximum likelihood estimator $\Sigma_\star$
  \begin{algorithmic}[1]
    \State construct the linear space $\cL_T$ with basis $\{B_1,\dots,B_d\}$
    \State set up the square polynomial system (considering only the entries in the upper triangle of the first equation of symmetric matrices)
    \[F_t = \{\Sigma K + K \Sigma = 2\Id_n,~ \langle B_i, U_t - K \rangle = 0 \text{ for all } i=1,\dots,d \}\]
    with variables $K = (k_{ij})_{ij},\, \Sigma = \sum_{i=1}^d x_i B_i \in \SS^n$ and $U_t = (1-t)U_0 + tU$
    \State for $t=0$ and start parameters $U_0 = \Id_n$, construct start solution $\Sigma_0 = K_0 = \Id_n$ of $F_0$
    \State track $(\Sigma_0, K_0)$ as $t\to 1$
    \State \Return $\Sigma_\star = \Sigma_1$
  \end{algorithmic}
\end{algorithm}

\begin{example}
    Consider the star tree on 25 leaves. The \emph{dual maximum likelihood degree} of this model, i.e.\ the number of \emph{complex} solutions to \eqref{eq:BMT_intersect_LSSM} for a generic choice of $S$, is $2^{24} - 25 = 16,\!777,\!191$, according to the formula given in \cite[Theorem 1.3]{boege2020reciprocal}. I.e.\ solving the dual likelihood equations directly would involve tracking more than 16 million paths, as suggested in \cite{sturmfels2020estimating}. Instead, we can find the dual MLE by tracking a single path via Algorithm~\ref{alg:BMT_dual_MLE}. This procedure can be carried out easily on a laptop and gives the dual MLE with an accuracy of about 12 digits within 2.8s in our implementation. 
\end{example}

\subsection{Comparisons with iterated Bregman projections}

\label{subsec:num_comp}
\begin{table}
    \centering
    \begin{tabular}{c|c|c} 
   Tree & SPT time (in ms) & IBP time (in ms)\\ 
  \hline
  star, 9 leaves & 8.78 & 1850 \\
    star, 10 leaves & 11.7 & 4430 \\ 
  star, 11 leaves & 20.2 & 8640 \\ 
  star, 12 leaves & 32.1 & 16800 \\ 
  3-reg caterpillar, 10 leaves & 41.8 & 1.00 \\ 
  3-reg caterpillar, 15 leaves & 519 &  5.40\\ 
  3-reg caterpillar, 20 leaves & 3150 &  12.7\\ 
  random $n=5,\ r=3$ & 1.18 & 15.8 \\
  random $n=7,\ r=3$ & 4.45 & 152 \\ 
  random $n=10,\ r=3$ & 29.5 & 2980 \\ 
  random $n=6,\ r=4$ & 3.09 & 45.9\\ 
  random $n=7,\ r=4$ & 7.52 &  263\\
\end{tabular}
\caption{Runtime comparisons of the single-path-tracking (SPT) method compared to iterative Bregman projections (IBP) on different Brownian motion tree models.}
\label{tab:Entropic}
\end{table}

We tested our implementation of Algorithm \ref{alg:BMT_dual_MLE} in \texttt{HomotopyContinuation.jl} against the Iterative Bregman Projection (IBP) algorithm, a standard algorithm used for Bregman estimation \cite{bauschke1997legendre,zwiernik2025entropic}, on several families of Brownian motion tree models, see \cite{zenodo} for our code.

The trees we consider are: the \emph{star tree} (with a single non-leaf vertex), the \emph{3-regular caterpillar} (where all internal vertices have total degree three and are arranged in a chain, see Figure \ref{fig:regcattree}) and a uniformly random sample of trees on $r$ internal vertices and $n$ non-root leaves. In each case, the runtimes reported in Table \ref{tab:Entropic} are an average over 10 runs with data matrix $S$ with entries uniformly random in $[1,101]$.

For star trees and random trees, the comparison is favourable towards single-path-tracking (SPT) with the gap increasing as the number of ratio of leaves to internal vertices increases. On the 3-regular caterpillar trees SPT performs worse than IBP. For star trees, our SPT method is hugely advantageous over IBP (first four rows of Table \ref{tab:Entropic}). This is likely due to the large number of hyperplanes to be minimised over during IBP.

\subsection{Tree inference}
\label{subsec:tree_inference}

In this subsection we explore model inference for BMT models using the dual MLE. The models have a particularly nice combinatorial structure allowing for explicit descriptions of the steps in the Metropolis--Hastings Algorithm \ref{alg_EntrInfer}.

Recall that a \emph{clade} $C_v$ of the tree $T$ is a subset of the non-root leaves of $T$ which are the descendants of a fixed internal vertex $v$. For a leaf $i$, we set $C_i = \{i\}$. 

\begin{lemma}
    \label{lem:dim_L_T}
    Let $T$ be a tree with $r$ internal vertices. Then $\dim \cL_T = n+r$ and a basis is given by 
    \[
        \cB_T=\{ B_{C_v} := \mathbf{1}_{C_v}\mathbf{1}_{C_v}^\top \,:\, v\in V_T \}.
    \]
\end{lemma}
\begin{proof}
    Let $v\in V_T$ and let $A_v \in \ZZ^{n\times n}$ be the matrix with ones in position $(u,w)$ if $\lca(u,w) = v$ and zeros otherwise.
    The $A_v$ form a basis of $\cL_{T}$, so $\dim \cL_T=n+r$.

    If $v$ is a leaf then $A_v=\mathbf{1}_{v}\mathbf{1}_{v}^\top=B_{C_v}$. If $v$ is an internal vertex then the set $\{(u,w)\,:\, \lca(u,w)=v\}$ consists exactly of the pairs of descendant leaves of $v$ which are not descendants of the same child of $v$. In that case, $A_v = B_{C_v}-\sum_{u \in \ch(v)}B_{C_u}$.
    Thus, $\cB_T$ is a spanning set of cardinality $\dim \cL_T$ and as such a basis.
\end{proof}
We now introduce an \emph{admissible step} between two trees. The set of trees reachable by a single admissible step from $T$ gives rise to the set of available moves $M(\cL_T)$ in Algorithm~\ref{alg_EntrInfer}.\par 
Consider the following two tree operations: contraction of an internal edge or splitting an internal vertex. The latter can be thought of as an inverse to edge contraction: we split an internal vertex $v$ with at least three children into two vertices $v_+$ and $v_-$ with a directed edge $v_+v_-$ between them---in doing so choosing which children of the original vertex become children of $v_+$ and which become children of $v_-$. The rules are that $v_-$ must have at least two children, $v_+$ must have at least two children (including $v_-$) and the parent of $v$ must be the parent of $v_+$. An admissible step consists of a contraction followed by a split. Such a step maintains the number of internal vertices and leaves.

\begin{lemma}
Suppose $T\rightarrow T'$ is an admissible step, then the new basis
\[\cB_{T'}=\cB_T\cup \{B_{C_{v'}}\}\setminus\{B_{C_v}\}\]
arises from $\cB_T$ by a single clade-exchange, for some vertices $v\in V_T,~v' \in V_{T'}$.
\end{lemma}

\begin{proof}
A contraction of a directed edge $uw$ simply removes the clade corresponding to the vertex $w$ otherwise leaving the clades of the tree unaffected. Splitting a vertex $v$ gives two clades $C_{v_+}=C_v$ and $C_{v_-} = \sqcup_{\nu \in \mathcal{V}} C_\nu$,
where $\mathcal{V}\subseteq \ch(v)$ is any subset of size $2 \leq |\mathcal{V}| \leq |\ch(v)|-1$.
Therefore, an admissible step replaces $B_{C_w}$ with $B_{C_{v_-}}$.   
\end{proof}

\begin{lemma}
    If $T\rightarrow T'$ is a nontrivial admissible step on trees $T$ and $T'$ on $n$ (non-root) leaves and $r$ internal vertices replacing $B_v$ with $B_{v'}$, then $B_{v'}\notin \cL_{T}$. In particular, $\dim \cL_{t}=\dim\cL_{0}$ for any $t\in [0,1]$, where $\cL_{t}$ is the linear space spanned by 
    \[ \cL_t = \langle \cB_T\setminus \{B_v\}\cup \{(1-t)B_v+tB_{v'}\}\rangle.\]
\end{lemma}

\begin{proof}
    Let $v'$ be the vertex $v_-\in V_{T'}$ coming from the split. Suppose that $B_{v'}=\sum_{u\in U}\alpha_uA_u$ for some $U\subseteq V_T$. By orthogonality of $A_u$, $\alpha_u \in \{0,1\}$. Let $i$ and $j$ be two leaves in $C_{v'}$ such that $v = \lca_T(C_{v'})$. Since the admissible step was nontrivial, $C_{v'} \subsetneq C_v$. Take a leaf $k \in C_v\setminus C_{v'}$. Then $\lca_T(i,j) = \lca_T(i,k) = v$, so $(B_{v'})_{ij} = 1$ and thus $\alpha_{v}=1$. But at the same time $(B_{v'})_{ik} = 0$ and $(A_v)_{ik}=1$ which would require $\alpha_v =0$, a contradiction.  
\end{proof}

The set of admissible tree steps can be used as a set of moves between the models $\cL_T$. 

\begin{proposition}
    Given trees $T$ and $T'$ with $n$ non-root leaves and $k$ vertices, there exists a path of admissible steps between them.
\end{proposition}
\begin{proof}
    By iteratively contracting along an edge in the longest chain, both $T$ and $T'$ can be transformed into caterpillar trees. All caterpillar trees on the same number of internal vertices and leaves can be transformed into each other by admissible steps since an edge contraction and a vertex split at the new vertex can arbitrarily redistribute leaves of neighbouring internal vertices.
\end{proof}

\begin{lemma}
    \label{lem:feasibility_BMT_clade_exchange}
    Along a path of admissible steps, we have $\cL_t \cap \LL_+^n\neq\emptyset$ for all $t\in [0,1]$.
\end{lemma}

\begin{proof}
    The negative identity matrix is contained in every $\cL_t\cap\LL^n_+$ since all singleton matrices corresponding to the leaves of the tree are always contained in $\cL_t$ and $\LL^n_+ = -\SS^n_+$.
\end{proof}

\begin{lemma}
    \label{lem:d(T)}
    Let $T$ be a tree. The number $d(T)$ of trees reachable from $T$ by a single admissible step is 
    \[
        d(T) =\! \sum_{(u,w)\in E_{\rm{int}}(T)} \Big(s(|\ch(u)|+|\ch(w)|-1) - s(|\ch(u)|) - s(|\ch(w)|) -1 + \! \sum_{v\in V_{\rm{int}}} s(|\ch(v)|) \Big),
    \]
    where $s(k) = 2^k-k-2$ is the number of ways to split a vertex with $k$ children.
\end{lemma}

\begin{proof}
    The clade that was removed in a clade-exchange uniquely specifies the edge that was contracted. Suppose this edge is $uw$. This leaves one vertex with $|\ch(u)|+|\ch(w)|-1$ children. The clade-exchange is then completed by splitting any of the vertices. There are 
    \[
        s(|\ch(u)|+|\ch(w)|-1) - s(|\ch(u)|) - s(|\ch(w)|) -1 + \! \sum_{v\in V_{\rm{int}}} s(|\ch(v)|)
    \]
    ways to do this, where $-1$ accounts for the fact that the original tree is not repeated.
\end{proof}

\begin{remark}
    The number $d(T)$ can vary between neighbouring trees. For example, consider the following two trees on five non-root leaves and three internal vertices: $T$ has proper non-singleton clades $\{\{1,2\},\{1,2,3\}\}$ and $T'$ has proper non-singleton clades $\{\{1,2\},\{3,4\}\}$. They are related by a single admissible step. However, by Lemma \ref{lem:d(T)} we compute $d(T)=14$ while $d(T') = 18$.
\end{remark}

With these combinatorial considerations at hand, we can make the path-tracking and rejection steps in lines 8--19 of Algorithm \ref{alg_EntrInfer} explicit as in Algorithm \ref{alg:TreeInfer_single_step} below. 

\begin{algorithm} 
\small
  \caption{Single-path-tracking and rejection tree step}
  \label{alg:TreeInfer_single_step}
  \textbf{Input:} start tree $T^{(0)}$ with clade basis $\cB_{T^{(0)}}=\{B_1,...,B_N\}$ and dual start MLE $x^{(0)}_\star$, neighbouring target tree $T^{(1)}$, sample covariance matrix $S\succ 0$ with inverse $U$ , rejection rate $\lambda>0$\\ 
  \textbf{Output:} $T^{(1)}$ with dual maximum likelihood estimator $x^{(1)}_\star$ or \texttt{rejection}
    \begin{algorithmic}[1]
    \State find $B_i, B_{i}^{'}$ such that $\cB_{T^{(0)}} \setminus \{B_i\}\cup B'_{i}=\cB_{T^{(1)}}$, the clade basis of $\cL_{T^{(1)}}$
        \State setup the square polynomial system 
        \[F_t = \{\Sigma^{(t)} K + K \Sigma^{(t)} = 2\Id_n,~ \langle B_j^{(t)}, U - K \rangle = 0 \text{ for all } j=1,\dots,N \}\]
        with variables $K = (k_{ij})_{ij},\, \Sigma^{(t)}(x) = \sum_{j=1}^N x_j B_j^{(t)} \in \SS^n$ and $B_j^{(t)} = B_j$ for all $j \neq i$ and  $B_i^{(t)} = (1-t)B_i+tB_i'$ for the swap $B_i \rightarrow B_i'$
        \State track $(x(t),K(t))$ as $t\to 1$ from start solution $(x^{(0)}_\star,\Sigma^{(0)}(x^0_\star)^{-1}) $
        \State $\alpha(T^{(0)}, T^{(1)}) \leftarrow \exp(\lambda (\ell^{\vee}(\Sigma^{(1)}) - \ell^{\vee}(\Sigma^{(0)}))) \frac{d(T^{(0)})}{d(T^{(1)})}$
        \State $u \leftarrow \mathrm{Unif}([0,1])$
        \If{$u < \alpha$} \Return $(T^{(1)},x(1))$ \EndIf
        \State \Return \texttt{rejection}
    \end{algorithmic}
\end{algorithm}

We make some remarks regarding the implementation of the tree inference algorithm.
\begin{enumerate}
    \item In practice we allow our algorithm to remember the dual MLEs of trees already visited to speed up computation.
    \item We have found the method to work particularly well with multiple different starting trees chosen at random to increase coverage of the tree space. This approach also naturally lends itself to parallelisation.
    \item One can also compute the dual MLE for each tree visited by doing the data homotopy as in Algorithm \ref{alg:BMT_dual_MLE} rather than tracking through the Grassmannian between different trees; depending on the data, one or the other can be faster.
\end{enumerate}

For an experimental implementation of Algorithm \ref{alg:TreeInfer_single_step}, we generated data from ten trees (each with three internal vertices and five non-root leaves) and added a Gaussian noise with covariance $10^{-4}\cdot \Id_5$. Using Algorithm \ref{alg_EntrInfer} with the tree step from Algorithm \ref{alg:TreeInfer_single_step} and choosing a new starting tree uniformly at random every 350 steps, the trees were recovered (and the dual MLEs computed) in an average of 1.65 seconds.
Picking instead a tree uniformly at random at each step and using Algorithm \ref{alg:BMT_dual_MLE} to compute its dual MLE via a data homotopy, we recovered the trees in an average of 2.65 seconds.

\subsection{From dual to primal MLE}
\label{subsec:dual_to_primal}
In the previous subsections we have focussed on the dual MLE for BMT models as it fits in the framework of Bregman estimators. In this last subsection we discuss the suitability of the dual MLE as a starting point for a gradient ascent to find the primal MLE. All considerations of this subsection hold for general linear Gaussian covariance models.

It was shown in \cite{zwiernik2017maximum} that the likelihood function is concave in a region around the sample covariance. Given this and the fact that the sample covariance, MLE and dual MLE all converge to the true covariance given enough samples it is natural to ask under what conditions we can guarantee that a gradient ascent started at the dual MLE converges to the primal MLE. We derive a lower bound for the probability this occurs.

Fix a linear Gaussian covariance model $\cM\subseteq \SS^n_+$ and a sample covariance matrix $S\succ 0$, and let $\Sigma_\star$ denote the dual MLE for model $\cM$ for data $S$.

\begin{proposition}
    \label{prop:grad_ascent}
    If $D_{\rm KL}(S,\Sigma_\star) < \tfrac{1}{2}\log 2 - \tfrac{1}{4}$, then the primal MLE $\Sigma^\star$ is unique and gradient ascent on $\cL_T$ initialised on $\Sigma_\star$ converges to $\Sigma^\star$.
\end{proposition}

\begin{proof}
    In \cite{zwiernik2017maximum} it is shown that the log-likelihood function is strictly concave on the region $\Delta_{2S} := \{\Sigma \,:\, 0\prec \Sigma \prec 2S\}$. Let $f(x) = x-1-\log x$ and let $\lambda_1,\dots,\lambda_n$ be the eigenvalues of $\Sigma^{-1/2}S\Sigma^{1/2}$. Then, by \eqref{eq:KL_div_Gaussian}, $D_{\rm KL}(S,\Sigma) = \tfrac{1}{2}\sum_{i=1}^{n}f(\lambda_i)$. We have $f\geq 0$ and, for $0<x\leq \tfrac{1}{2}$, $f(x)\geq f(\tfrac{1}{2}) = \log 2 - \tfrac{1}{2}$. Therefore, if $\ell(\Sigma) \geq \ell(\Sigma_\star)$, then $D_{\rm KL}(S,\Sigma) \leq D_{\rm KL}(S,\Sigma_\star) = \tfrac{1}{2}\log 2 - \tfrac{1}{4}$ and $\Sigma\in \Delta_{2S}$. In other words, the level-superset of $\ell(\Sigma_\star)$ is contained in $\Delta_{2S}$. The claim then follows since $\ell$ is concave on $\Delta_{2S}$ and $\Delta_{2S}$ is compact.
\end{proof}

If $S$ is obtained from independent Gaussian observations, we can bound the probability that the condition in Proposition \ref{prop:grad_ascent} is satisfied, and hence, that gradient ascent with initialisation at $\Sigma_\star$ succeeds in finding $\Sigma^\star$.

\begin{theorem}
    \label{thm:prop_primal_MLE_succeeds}
    Let $\cM\subseteq\SS^n_+$ be a linear Gaussian covariance model and suppose the true covariance matrix $\Sigma_0$ lies in the model $\Sigma_0\in \cM_T$. Let $S = \tfrac{1}{N} \sum_{i=1}^N X_i X_i^\top$ be the sample covariance matrix for i.i.d.\ $X_i\sim \mathcal{N}(0,\Sigma_0)$ with $N>n+1$. Then
    \[
        \PP \big(D_{\rm KL} (S,\Sigma_\star) < \tfrac{1}{2}\log 2 - \tfrac{1}{4}\big) 
        \geq 1 - \frac{2n(n+1)}{(N-n-1)(\log 2 -\tfrac{1}{2})}.
    \]
\end{theorem}

\begin{proof}
    As in the proof of Proposition \ref{prop:grad_ascent} let $f(x) = x - 1 -\log x$. We can express $D_{\rm KL}(\Sigma, S)$ (note the swap between $S$ and $\Sigma$) as $D_{\rm KL}(\Sigma, S) = \tfrac{1}{2} \sum_{i=1}^{n} f(\lambda_i^{-1})$, where again $\lambda_i$ are the eigenvalues of $\Sigma^{-1/2}S\Sigma^{1/2}$. Note that, for $x\geq \tfrac{1}{2}$, $f(x^{-1})\leq 2f(x)$ by elementary calculus. If we assume $D_{\rm KL}(\Sigma, S) < \tfrac{1}{2}\log 2 -\tfrac{1}{4}$, then all eigenvalues must satisfy $\lambda_i^{-1} > \tfrac{1}{2}$ and hence $D_{\rm KL}(S, \Sigma) \leq 2 D_{\rm KL}(\Sigma, S)$. \par

    Let us now assume $D_{\rm KL}(\Sigma, S) < \tfrac{1}{4}\log 2 - \tfrac{1}{8}$, then, by optimality of the dual MLE, the same holds for $D_{\rm KL}(\Sigma_\star, S)$ and therefore $D_{\rm KL}(S, \Sigma_\star) < \tfrac{1}{2}\log 2 -\tfrac{1}{4}$. \par

    Let $W=\Sigma_0^{-1/2} S \Sigma_0^{1/2}$. By the assumption $N>n+1$, $S$ is invertible almost surely. Since $NW \sim\mathcal{W}_n(N,\Id_n)$ follows the Wishart distribution, the expectations are given by $\mathbb{E}[W]=\Id_n$ and
    $\mathbb{E}[W^{-1}]=\frac{N}{N-n-1}\Id_n$, see \cite[\S 7.3]{Hoff2009}. Therefore,
    \[
        \mathbb{E} [D_{\rm KL}(\Sigma_0,S)] \leq \mathbb{E} [D_{\rm KL}(\Sigma_0,S) + D_{\rm KL}(S,\Sigma_0)] = \mathbb{E} [\tr(W + W^{-1}-2\Id_n)] = \frac{n(n+1)}{N-n-1}.
    \]
    Then the claim follows by applying Markov's inequality. 
\end{proof}

\printbibliography

\bigskip \medskip

\noindent
\footnotesize {\bf Authors' addresses:}

\noindent Joseph Leach, University of Oxford, \url{joseph.leach@sjc.ox.ac.uk}

\noindent Maximilian Wiesmann, CSBD / MPIPKS / MPI-CBG / TU Dresden, \url{wiesmann@pks.mpg.de}

\end{document}